\documentclass[11pt,reqno]{amsart}
\usepackage{graphicx}
\usepackage{color}
\usepackage{amsmath,amssymb,amsthm,amsfonts}
\usepackage{hyperref}
\usepackage{mathdots}
\usepackage[foot]{amsaddr}
\usepackage{cases}
\usepackage[numbers,sort&compress]{natbib}
\usepackage{multicol}
\usepackage{enumerate}
\usepackage{enumitem}
\usepackage{tikz}
\usepackage{tikz-3dplot}
\usetikzlibrary{calc}
\usepackage{caption}
\usepackage{subcaption}
\DeclareMathOperator{\curl}{curl}
\usetikzlibrary{decorations.pathmorphing} 

\hypersetup{CJKbookmarks=true}

\hypersetup{hidelinks}
\numberwithin{equation}{section}

\def\Div{\operatorname{div}}

\newtheorem{thm}{Theorem}[section]

\newtheorem{lemma}[thm]{Lemma}
\newtheorem{theorem}[thm]{Theorem}

\theoremstyle{definition}
\newtheorem{definition}{Definition}[section]
\newtheorem{remark}{Remark}[section]

\begin{document}
	\title[]{A Blow-up Criterion for Three-Dimensional Compressible Non-Isentropic Micropolar Fluid Equations with Far Field Vacuum}
	\author{Houbin Guo$^{1}$, Changjiang Zhu$^{2,*}$, Qiaolong Zhu$^{3}$}
    \thanks{*Corresponding author.}
	\address{$^{1,2,3}$School of Mathematics, South China University of Technology, Guangzhou, China, 510640.}
	\email{$^1$maghb@mail.scut.edu.cn}
	\email{$^2$machjzhu@scut.edu.cn}
	\email{$^3$mazhuqiaolong@mail.scut.edu.cn}

\begin{abstract}
In this paper, we consider the Cauchy problem for the three-dimensional compressible non-isentropic micropolar fluid equations with far field vacuum. Assuming only that the viscosity coefficients satisfy the physical constraints, we establish a blow-up criterion in terms of uniform bounds on the density and integral bounds on the absolute temperature. The key to the proof is to close the energy estimates for the velocity and the microrotational velocity without imposing any additional restrictions on the viscosity coefficients. To this end, we make full use of a weighted div-curl identity and the structure of the coupled equations.

\vspace{6mm}

\vspace{3mm}
\end{abstract}
\maketitle

\section{Introduction}
The micropolar fluid model was first introduced by Eringen \cite{Eringen} to describe microrotation and
spin inertia. This model has been widely used to study complex fluids such as blood, polymer suspensions, and liquid crystals. In this paper, we consider the three-dimensional micropolar fluid equations with heat conduction (see~\cite{Lukaszewicz}), which can be written as
\begin{align}\label{model}
	\left\{
	\begin{array}{l}
		\rho_t+\Div(\rho u)=0,
		\\[3pt]
		\rho(u_t+u\cdot\nabla{u})+\nabla{P}=(\lambda+\mu-\mu_r)\nabla\Div{u}+(\mu+\mu_r)\Delta{u}+2\mu_r\curl\omega,
		\\[3pt]
		\rho(\omega_t+u\cdot\nabla{\omega})=2\mu_r(\curl u-2\omega)+(c_0+c_d-c_a)\nabla\Div\omega+(c_a+c_d)\Delta\omega,
		\\[3pt]
		c_\nu\rho(\theta_t+u\cdot\nabla\theta)=-P\Div u+\kappa\Delta\theta+\lambda(\Div u)^2+\frac{\mu}{2}|\nabla{u}+(\nabla u)^T|^2+4\mu_r|\frac{1}{2}\curl u-\omega|^2
		\\[3pt]
		\qquad\qquad\qquad\qquad+c_0(\Div\omega)^2+(c_a+c_d)\nabla\omega:\nabla\omega+(c_d-c_a)\nabla\omega:(\nabla\omega)^T,
	\end{array}
	\right.
\end{align}
where $\rho=\rho(x,t)$, $u=(u^1,u^2,u^3)^T(x,t)$, $\omega=(\omega^1,\omega^2,\omega^3)^T(x,t)$, and $\theta=\theta(x,t)$ represent the density, velocity, microrotational velocity, and absolute temperature, respectively. The pressure is given by $P=R\rho\theta$, where $R$ is a constant. The constants $c_\nu$ and $\kappa$ denote the specific heat at constant volume and the heat conductivity, respectively. The constant viscosity coefficients $\mu$, $\lambda$, $\mu_r$, $c_0$, $c_a$, and $c_d$ satisfy the following physical constraints
\begin{align}\label{viscosity}
	\begin{cases}
\mu>0, \quad 3\lambda+2\mu\geq0, \quad \mu_r>0,
\\
c_d>0, \quad 3c_0+2c_d\geq0, \quad c_a>0.
	\end{cases}
\end{align}
We consider the Cauchy problem for~\eqref{model} with the initial data
\begin{align}\label{initial}
(\rho,  u, \omega, \theta)(x,0)=(\rho_0, u_0, \omega_0, \theta_0)(x), \quad x\in\mathbb{R}^3,
\end{align}
and the far field condition
\begin{align}\label{far_field}
	(\rho, u, \omega, \theta)\to(0, 0, 0, 0), \quad   \text{as}~|x|\to\infty,~~~t\geq0.
\end{align}
The global well-posedness of the three-dimensional compressible non-isentropic micropolar fluid equations \eqref{model} has been extensively studied. In the absence of vacuum, Liu and
Zhang \cite{Liu_Zhang} investigated the global well-posedness and optimal decay rates of classical solutions to \eqref{model} near a constant equilibrium state. For the case without heat conduction, we refer to \cite{Liu_Huang_Zhang, Liang_Li_Zhai} for global well-posedness results. In the presence of vacuum, new difficulties arise from the degeneracy of the equations in the vacuum region. When the far field density is positive and vacuum is allowed in the interior, Huang, Liu, and Zhang \cite{Huang_Liu_Zhang} established the global existence and uniqueness of classical solutions to the Cauchy problem for \eqref{model} under the assumption that the initial energy is sufficiently small. For the case of far field vacuum, Liu, Liu, and Zhou \cite{Liu_Liu_Zhou} proved the global existence and uniqueness of strong solutions to \eqref{model} with small initial energy and obtained exponential decay estimates under a stronger smallness assumption. Chen, Liu, and Zhong \cite{Chen_Liu_Zhong} also established the global well-posedness of strong solutions for sufficiently small initial mass. In \cite{Liu_Zhong}, Liu and Zhong derived more delicate estimates and proved the global existence of strong solutions under a suitable smallness condition. In particular, the smallness threshold depends only on the physical parameters and the initial mass and is independent of the other norms of the initial data.

Although global well-posedness has been established under various smallness assumptions, it remains a challenging problem to establish the global existence of strong solutions to the compressible non-isentropic micropolar fluid equations for general large initial data. As a first step, we investigate a blow-up criterion for strong solutions to the compressible non-isentropic micropolar fluid equations. For the three-dimensional compressible isentropic micropolar fluid equations with far field vacuum, blow-up criteria for strong solutions have been extensively studied
(see \cite{Chen, Chen_Huang_Zhang, Hou_Xu}). Let $T^*$ be the maximal time of existence of a strong solution and assume that $0<T^*<+\infty$. Then the blow-up criterions can be summed as follows:

Chen \cite{Chen} first studied the blow-up of strong solutions to this system and showed that
$$
\limsup_{t\to T^*}\int_0^{t}\|\nabla u\|_{L^\infty}dt=\infty.
$$

Subsequently, Chen, Huang, and Zhang \cite{Chen_Huang_Zhang} obtained the Serrin-type blow-up criterion
$$
\limsup_{t\to T^*}\left(\|\rho\|_{L^\infty(0,t; L^\infty)}+\|\rho^{\frac{1}{2}}u\|_{L^s(0,t;L^r)}\right)=\infty,
$$
where $\frac{2}{s}+\frac{3}{r}\leq1$, $s>1$, and $3<r\leq\infty$. Neither of the above two criteria requires any additional technical restrictions on the viscosity coefficients.

Under additional restrictions on the viscosity coefficients, Hou and Xu \cite{Hou_Xu} further obtained a blow-up criterion involving only the density, that is,
$$
\limsup_{t\to T^*}\|\rho\|_{L^\infty(0,t;L^q)}=\infty,
$$
for some $q$ satisfying $1<q<\infty$.

For the non-isentropic case, however, relatively few results have been established. By making use of the structure of \eqref{model}, Wei and Zhong \cite{Wei_Zhong} established a Serrin-type blow-up criterion in terms of the density $\rho$, the velocity $u$, and the microrotational velocity $\omega$ (see Lemma \ref{lem_serrin_blowup} below). Recently, for the non-isentropic Navier-Stokes equations, Feireisl, Wen, and Zhu \cite{Feireisl_Wen_Zhu} established a blow-up criterion involving only the density and the absolute temperature without imposing any additional restrictions on the viscosity coefficients, thereby giving a rigorous proof of Nash's conjecture. In view of these results, a natural question for the compressible non-isentropic micropolar fluid equations is whether, as in the case of the non-isentropic
Navier-Stokes equations, one can control the velocity and the
microrotational velocity in terms of the density and the absolute temperature. The main difficulty is to control both the velocity and the
microrotational velocity. By deriving refined estimates for the coupled equations and making use of a weighted div-curl identity, we establish a blow-up criterion in terms of a uniform upper bound for the density and an integral bound for the absolute temperature.

Before stating the main result, we introduce the notation and conventions used throughout this paper. We set
\begin{align*}
\int_{\mathbb{R}^3}fdx\triangleq\int f dx, \quad \dot{f}\triangleq f_t+u\cdot\nabla{f}.
\end{align*}
For a vector-valued function $v=(v_1,v_2,v_3)^T(x,t)$, vectors $a,b\in\mathbb{R}^3$, and $3\times3$ matrices $D=(D_{ij})$ and $E=(E_{ij})$, we use the conventions
\begin{align*}
(\nabla v)_{ij}=\partial_jv_i,\quad  (a\otimes b)_{ij}=a_ib_j,\quad D:E=\sum_{i,j=1}^3D_{ij}E_{ij},\quad |D|^2=D:D.
\end{align*}
For convenience in the subsequent analysis, we set
\begin{align}
  Q_u&=\lambda|\Div u|^2+\frac{\mu}{2}\bigl|\nabla u+(\nabla u)^T\bigr|^2, \label{Q_u}\\
  Q_\omega&=(c_a+c_d)|\nabla\omega|^2+(c_d-c_a)\nabla\omega:(\nabla\omega)^T+c_0|\Div\omega|^2 .\label{Q_omega}
\end{align}

For $1\leq p\leq\infty$ and any positive integer $k$, the standard homogeneous and inhomogeneous Sobolev spaces are defined by
\begin{align*}
	\left\{
\begin{array}{l}
L^p=L^p(\mathbb{R}^3),\quad D^{k,p}=\{v\in L_{loc}^1(\mathbb{R}^3):\|\nabla^kv\|_{L^p}<\infty\},
\\
W^{k,p}=L^p\cap D^{k,p}, \quad H^k=W^{k,2}, \quad D^k=D^{k,2},
\\
D_0^1=\left\{v\in L^6(\mathbb{R}^3):\|\nabla v\|_{L^2}<\infty\right\}.
\end{array}
	\right.
\end{align*}

Next, we give the definition of a strong solution to \eqref{model}.
\begin{definition}\label{regularity}
Let $T>0$. If, for some $q\in(3,6)$, the quadruple $(\rho,u,\omega,\theta)$ satisfies
\begin{align*}
\left\{
\begin{array}{l}
\rho\geq0, \quad \theta\geq0, \quad \rho\in C([0,T];L^{1}\cap H^{1}\cap W^{1,q}),\quad \rho_t \in C([0,T];L^{2}\cap L^{q}),
\\[3pt]
(u,\theta)\in C([0,T];D_{0}^{1}\cap D^{2})\cap L^{2}([0,T];D^{2,q}),
\\[3pt]
\omega\in C([0,T];H^{2})\cap L^{2}([0,T];D^{2,q}),
\\[3pt]
(\nabla u_t,\nabla\omega_t,\nabla\theta_t)\in L^{2}([0,T];L^{2}),
\\[3pt]
(\rho^{\frac{1}{2}}u_t, \rho^{\frac{1}{2}}\omega_t, \rho^{\frac{1}{2}}\theta_t)\in L^{\infty}([0,T];L^{2}),
\end{array}
\right.
\end{align*}
and satisfies \eqref{model} almost everywhere in $\mathbb{R}^3\times(0,T)$ together with the initial condition \eqref{initial} and the far field condition~\eqref{far_field}, then $(\rho,u,\omega,\theta)$ is called a strong solution to the Cauchy problem~\eqref{model}-\eqref{far_field} on $\mathbb{R}^3\times[0,T]$.
\end{definition}
The main result of this paper can be stated as follows.
\begin{theorem}\label{thm1.1}
Let $\tilde\rho>0$ and $q\in(3,6)$. Assume that the initial data $(\rho_0,u_0,\omega_0,\theta_0)$ satisfy
\begin{align}\label{initial_1}
0\leq\rho_0\leq\tilde\rho, \quad \theta_0\geq0, \quad \rho_0\in L^1\cap H^1\cap W^{1,q}, \quad (u_0, \theta_0)\in D^2\cap D^1_0, \quad\omega_0\in H^2,
\end{align}
and the compatibility conditions
\begin{align}\label{compatibility_condition}
\left\{
\begin{array}{l}
(\lambda+\mu-\mu_r)\nabla{\Div}u_0+(\mu+\mu_r)\Delta u_0-R\nabla(\rho_0\theta_0)+2\mu_r\curl\omega_0=\sqrt{\rho_0}g_1,
\\[4pt]
2\mu_r(\curl u_0-2\omega_0)+(c_0+c_d-c_a)\nabla\Div\omega_0+(c_a+c_d)\Delta\omega_0=\sqrt{\rho_0}g_2,
\\[4pt]
-R\rho_0\theta_0\Div u_0+\lambda(\Div u_0)^2+\frac{\mu}{2}\left|\nabla u_0+(\nabla u_0)^T\right|^2+4\mu_r\left|\frac{1}{2}\curl u_0-\omega_0
\right|^2
\\[4pt]
+c_0(\Div\omega_0)^2+(c_a+c_d)\nabla\omega_0:\nabla\omega_0+(c_d-c_a)\nabla\omega_0:(\nabla\omega_0)^T+\kappa\Delta\theta_0=\sqrt{\rho_0}g_3,
\end{array}
\right.
\end{align}
where $g_i\in L^2~(i=1,2,3)$. Let $(\rho,u,\omega,\theta)$ be a strong solution to the Cauchy problem \eqref{model}-\eqref{far_field}. If $T^*<+\infty$ is the maximal time of existence of the strong solution, then
\begin{align}\label{blowup_criterion}
\limsup_{t\to T^*}\left(
\|\rho\|_{L^\infty(0,t; L^\infty)}+\|\theta\|_{L^s(0,t; L^r)}\right)=\infty,
\end{align}
for any $r\in(\frac{3}{2},\infty]$ and $s\in[1,\infty]$ satisfying $\frac{2}{s}+\frac{3}{r}\leq2$.
\end{theorem}
\begin{remark}
Under the assumptions of Theorem \ref{thm1.1}, the local existence of a strong solution can be established by an argument similar to that in \cite{Cho_Kim1}. Thus, $T^*>0$ is well defined.
\end{remark}

We briefly describe the main difficulties and the ideas of the proof. Our argument is motivated  by the work of Feireisl, Wen and Zhu \cite{Feireisl_Wen_Zhu}. In \cite{Feireisl_Wen_Zhu}, the authors established a blow-up criterion for the non-isentropic Navier-Stokes equations without the additional restrictions on the shear viscosity $\mu$ and the bulk viscosity $\lambda$ used in earlier studies of compressible flows (see~\cite{Huang_Li_Xin, Sun_Wang_Zhang, Wen_Zhu}). To avoid imposing any additional
restrictions on $\mu$ and $\lambda$, we need to control the term of indefinite sign
$$
8(\mu+\lambda)\int\Div u|u|u\cdot\nabla|u|dx.
$$
To this end, following \cite{Feireisl_Wen_Zhu}, we introduce the quantity
$$
\int\bigg(\rho|u|^4-Ac_\nu\rho|u|^2\theta\bigg)dx,
$$
where $A$ is a constant. The advantage of introducing this quantity is that we can make use of the nonlinear term $Q_u$ in the temperature equation. When $\lambda>0$, we rewrite $Q_u$ as in \eqref{reformulate_Q_u}. The terms involving $\Div u$ arising from Cauchy's inequality can be
absorbed by the contribution of $Q_u$. When $\lambda\leq0$, a direct application of Cauchy's inequality allows us to absorb both terms into the left-hand side. For details, see Lemma \ref{lem_rho_u^4_theta}.

For the microrotational velocity, we introduce the analogous quantity
$$
\int\bigg(\rho|\omega|^4-Bc_\nu\rho|\omega|^2\theta\bigg)dx,
$$
which satisfies \eqref{rho_omega^41}. Here we encounter an additional difficulty that does not arise in \cite{Feireisl_Wen_Zhu}. We need to control two terms of indefinite sign
$$
4(c_0+c_d-c_a)\int|\omega|^2|\Div\omega|^2dx,\quad  8(c_0+c_d-c_a)\int\Div\omega|\omega|\omega\cdot\nabla|\omega|dx.
$$
Following the argument in \cite{Feireisl_Wen_Zhu}, one might try to control the above two terms by the contribution of $\Div\omega$ in the decomposition \eqref{reformulate_Q_omega} of $Q_\omega$. However, the coefficient of $|\Div\omega|^2$ vanishes when $3c_0+2c_d=0$. To overcome this difficulty, we make use of the contribution of $\curl\omega$ in $Q_\omega$. We express the divergence terms in \eqref{rho_omega^41} in terms of the curl. More precisely, applying the weighted div-curl identity in Lemma \ref{lem_div_curl}, we rewrite \eqref{rho_omega^41} as \eqref{rho_omega^4+rho_theta}. This enables us to control both terms of indefinite sign by the term involving $\curl\omega$ in $Q_\omega$. For details, see Lemma \ref{lem_rho_omega^4_theta}.

The rest of this paper is organized as follows. Section \ref{section2} presents some basic inequalities and estimates needed in the subsequent analysis. In Section \ref{section3}, we give the proof of Theorem \ref{thm1.1}.

\section{Preliminaries}\label{section2}
In this section, we recall some known results and basic inequalities which will be used below. We begin with the local existence and uniqueness of strong solutions to the Cauchy problem \eqref{model}-\eqref{far_field}. This result can be obtained by an argument similar to that in \cite{Cho_Kim1}.
\begin{lemma}
Assume that the initial data $(\rho_0, u_0, \omega_0, \theta_0)$ satisfy \eqref{initial_1} and \eqref{compatibility_condition}. Then there exists a time $t_0\in(0,+\infty)$ such that the Cauchy problem \eqref{model}-\eqref{far_field} admits a unique strong solution on $\mathbb{R}^3\times(0, t_0]$ in the sense of Definition \ref{regularity}.
\end{lemma}
The following well-known Gagliardo-Nirenberg inequalities will be used frequently below.
\begin{lemma}[\cite{Nirenberg}]\label{Gagliardo}
For $p\in[2,6]$, $q\in(1,\infty)$, and $r\in(3,\infty)$, there exists a constant $C>0$ that may depend on
$p$, $q$, and $r$ such that for all $f\in H^1$ and $g\in L^q\cap D^{1,r}$, we have
\begin{align}
\|f\|_{L^p}^p&\leq C\|f\|_{L^2}^{\frac{6-p}{2}}\|\nabla f\|_{L^2}^{\frac{3p-6}{2}}, \label{Gagliardo1}
\\
\|g\|_{L^\infty}&\leq C\|g\|_{L^q}^{\frac{q(r-3)}{3r+q(r-3)}}\|\nabla g\|_{L^r}^{\frac{3r}{3r+q(r-3)}}. \label{Gagliardo2}
\end{align}
\end{lemma}
To derive an estimate for $\int\rho|\omega|^4dx$ even in the case $3c_0+2c_d=0$, we need the following weighted div-curl identity. The corresponding pointwise identity can be found in \cite{Lin1,Lin2}. For a proof in the case $\Div v=0$, see \cite{He_Xu_Yu}.
\begin{lemma}\label{lem_div_curl}
Let $\varphi(x)$ be a nonnegative function on $\mathbb{R}^3$ such that $\sqrt{\varphi}\in H_{loc}^1(\mathbb{R}^3)$. If a vector field $v(x)\in D_0^1$ satisfies

\begin{align*}
\sqrt{\varphi}\nabla v\in L^2,\quad |v||\nabla\sqrt{\varphi}|\in L^2,
\end{align*}
then we obtain
\begin{equation}\label{weight_Hodge}
\begin{aligned}
\int\varphi|\nabla v|^2dx=\int\varphi|\Div v|^2dx+\int\varphi|\curl v|^2dx+\int\nabla\varphi\cdot\left(v\Div v-v\cdot\nabla v\right)dx.
\end{aligned}
\end{equation}
\end{lemma}
Next, we define the effective viscous flux $F$ and the modified vorticity $\bar\omega$ by
\begin{align}\label{effective_viscous_flux}
F=(2\mu+\lambda)\Div u-P, \quad \bar\omega=\curl u-2\omega.
\end{align}
It follows from~\eqref{model}$_2$ and~\eqref{model}$_3$ that
\begin{align}\label{model1}
\begin{cases}
\rho\dot{u}=\nabla F-\mu\curl\curl{u}-\mu_r\curl\bar\omega,
\\
\rho\dot\omega=2\mu_r\bar\omega+(c_0+c_d-c_a)\nabla\Div\omega+(c_a+c_d)\Delta\omega.
\end{cases}
\end{align}
Using the above equations, we derive the following estimates for $(\rho, u, \omega, \theta)$.
\begin{lemma}
Let $(\rho, u, \omega, \theta)$ be a smooth solution to \eqref{model}-\eqref{far_field}. Then there exists a positive constant $C$ such that
\begin{align}
&\|\nabla F\|_{L^2}^2\leq C\|\rho\dot{u}\|_{L^2}^2, \label{nabla_F_L^2}
	\\
&\|\nabla\curl u\|_{L^2}^2+\|\nabla^2\omega\|_{L^2}^2+\|\nabla\bar\omega\|_{L^2}^2\leq C\left(\|\rho\dot{u}\|_{L^2}^2+\|\rho\dot\omega\|_{L^2}^2\right), \label{nabla_curl_u_L^2}
\\
&\|\nabla u\|_{L^6}^2\leq C\left(\|\rho\dot u\|_{L^2}^2+\|\rho\dot\omega\|_{L^2}^2+\|\rho\theta\|_{L^6}^2\right). \label{nabla_u_L^6}
\end{align}
\end{lemma}
\begin{proof}
Taking the divergence of \eqref{model1}$_1$ and applying the standard $L^2$ estimate, we obtain \eqref{nabla_F_L^2}.

Next, multiplying \eqref{model1}$_1$ and \eqref{model1}$_2$ by $-\curl\curl u$ and $\Delta\omega$, respectively, integrating by parts over $\mathbb{R}^3$, and adding the two identities, we get
\begin{equation*}
\begin{aligned}[b]
&\mu\|\nabla\curl u\|_{L^2}^2+\mu_r\int\nabla\bar\omega:\nabla\curl udx+(c_a+c_d)\|\nabla^2\omega\|_{L^2}^2
\\
&\quad+(c_0+c_d-c_a)\|\nabla\Div\omega\|_{L^2}^2-2\mu_r\int\nabla\bar\omega:\nabla\omega dx
\\
&=-\int\rho\dot{u}\cdot\curl\curl udx+\int\rho\dot{\omega}\cdot\Delta\omega dx.
\end{aligned}
\end{equation*}
Here we have used the facts that $\int\nabla F\cdot\curl\curl udx=0$ and $\curl\curl\curl u=-\Delta\curl u$. Using $\|\nabla^2\omega\|_{L^2}^2=\|\nabla\curl\omega\|_{L^2}^2+\|\nabla\Div\omega\|_{L^2}^2$, $\int\nabla\bar\omega:\nabla\curl udx-2\int\nabla\bar\omega:\nabla\omega dx=\|\nabla\bar\omega\|_{L^2}^2$, and Young's inequality in the above identity, we obtain~\eqref{nabla_curl_u_L^2}.

Finally, by \eqref{effective_viscous_flux}, \eqref{nabla_F_L^2}, \eqref{nabla_curl_u_L^2}, and the inequality $\|\nabla u\|_{L^6}^2\leq C\left(\|\Div u\|_{L^6}^2+\|\curl u\|_{L^6}^2\right)$, we obtain \eqref{nabla_u_L^6}.
\end{proof}
To conclude this section, we recall the following Serrin-type blow-up criterion, which will be used in the proof of Theorem \ref{thm1.1}. For the proof, we refer to \cite[Theorem~1.1]{Wei_Zhong}.
\begin{lemma}\label{lem_serrin_blowup}
Let $(\rho, u, \omega, \theta)$ be a strong solution to the Cauchy
problem \eqref{model}-\eqref{far_field} with initial data satisfying \eqref{initial_1} and \eqref{compatibility_condition}. If $T^*<+\infty$ is the maximal time of existence of the strong solution, then
\begin{align}\label{zhong_blowup}
\limsup_{t\to T^*}\left(
\|\rho\|_{L^\infty(0,t; L^\infty)}+\|u\|_{L^{s_1}(0,t; L^{r_1})}+\|\omega\|_{L^{s_2}(0,t; L^{r_2})}\right)=\infty,
\end{align}
where $r_i$ and $s_i$ satisfy
\begin{align}\label{serrin_index}
\frac{2}{s_i}+\frac{3}{r_i}\leq1,\quad s_i>1,\quad 3<r_i\leq+\infty,\quad i=1,2.		
\end{align}
\end{lemma}

\section{Proof of Theorem \ref{thm1.1}}\label{section3}
Suppose that $T^*<+\infty$ and that there exist exponents $r\in(\frac{3}{2},\infty]$ and $s\in[1,\infty]$ satisfying $\frac{2}{s}+\frac{3}{r}\leq2$ such that for any $T\in(0,T^*)$, we have
\begin{align}\label{bound_condition}
\|\rho\|_{L^\infty(0,T; L^\infty)}+\|\theta\|_{L^s(0,T; L^r)}\leq M<\infty.
\end{align}
Our aim is to show that under~\eqref{bound_condition} and the assumptions of
Theorem~\ref{thm1.1}, there exist a positive constant $C$, depending only on $M$, $\rho_0$, $u_0$,
$\omega_0$, $\theta_0$, $\mu$, $\lambda$, $\mu_r$, $c_0$, $c_a$, $c_d$, $\kappa$, $R$, $c_\nu$, and $T^*$,
and exponents $r_i,~s_i,~i=1,2$ satisfying~\eqref{serrin_index} such that
\begin{align}\label{aim}
\|u\|_{L^{s_1}(0,T; L^{r_1})}+\|\omega\|_{L^{s_2}(0,T; L^{r_2})}\leq M_1.
\end{align}
Then \eqref{bound_condition} and \eqref{aim} contradict the Serrin-type blow-up criterion stated in Lemma \ref{lem_serrin_blowup}.

Throughout the rest of this section, we use $C$ to denote a generic positive constant depending only on
$M$, $\rho_0$, $u_0$, $\omega_0$, $\theta_0$, $\mu$, $\lambda$, $\mu_r$, $c_d$, $c_0$, $c_a$, $\kappa$,
$R$, $c_\nu$, and $T^*$. We write $C_\alpha$ when $C$ may also depend on $\alpha$.
\begin{lemma}\label{lem_rho_u^4_theta}
Under the assumptions of Theorem \ref{thm1.1} and \eqref{bound_condition}, for any sufficiently small $\varepsilon>0$, we have
\begin{equation}
	\label{rho_u^4_theta}
	\begin{aligned}
		[b]
&\frac{d}{dt}\int\bigg(\rho|u|^4-Ac_\nu\rho\theta|u|^2\bigg)dx+\frac{\mu}{2}\int|u|^2|\nabla u|^2dx+\frac{A\mu_r}{2}\int|\bar\omega|^2|u|^2dx+\frac{A}{2}\int|u|^2Q_\omega dx
\\
&\leq\varepsilon\int\rho|u_t|^2dx+C_A\int|\nabla\theta|^2dx+C_{A,\varepsilon}\|\theta\|_{L^r}^{\frac{2r}{2r-3}}\int\bigg(\rho\theta^2+\rho|u|^4\bigg)dx,
	\end{aligned}
\end{equation}
where the constant $A$ is given by
\begin{align}\label{A}
A=
\begin{cases}
\dfrac{2C\mu_r}{\mu}, & -\dfrac{2\mu}{3}\leq\lambda\leq 0,\\[8pt]
\max\left\{
\dfrac{12\lambda(\mu+\lambda)}
{\mu(3\lambda+2\mu)},\,\dfrac{2C\mu_r}{\mu}
\right\}, & \lambda>0.
\end{cases}
\end{align}
\end{lemma}
\begin{proof}
By \eqref{effective_viscous_flux}, we can rewrite \eqref{model}$_2$ as
\begin{align*}
\rho\dot{u}+\nabla{P}=(\lambda+\mu)\nabla\Div{u}+\mu\Delta{u}-\mu_r\curl\bar\omega.
\end{align*}
Multiplying this equation by $4|u|^2u$ and integrating by parts over $\mathbb{R}^3$, we obtain
\begin{equation}\label{rho_u^4}
	\begin{aligned}[b]
&\frac{d}{dt}\int\rho|u|^4dx+4(\lambda+\mu)\int|\Div u|^2|u|^2dx
+4\mu\int|u|^2|\nabla u|^2dx+8\mu\int|u|^2|\nabla|u||^2dx
\\
&=4\int P\Div(u|u|^2)dx-8(\lambda+\mu)\int\Div u|u|u\cdot\nabla|u|dx-4\mu_r\int\bar\omega\cdot\curl(u|u|^2)dx.
	\end{aligned}
\end{equation}
Next, multiplying~\eqref{model}$_4$ by $A|u|^2$ and integrating by parts over $\mathbb{R}^3$, we get
\begin{equation}\label{rho_theta}
	\begin{aligned}[b]
&A\int|u|^2Q_udx+A\int|u|^2Q_\omega dx+A\mu_r\int|u|^2|\bar\omega|^2dx
\\
&=Ac_\nu\frac{d}{dt}\int\rho\theta|u|^2dx-2Ac_\nu\int\rho\theta u\cdot\dot{u}dx+A\int P|u|^2\Div udx+A\kappa\int\nabla|u|^2\cdot\nabla\theta dx.
	\end{aligned}
\end{equation}
Adding \eqref{rho_u^4} and \eqref{rho_theta} and using \eqref{bound_condition} and Young's inequality, we get
\begin{equation}\label{rho_u^4+rho_theta}
	\begin{aligned}[b]
&\frac{d}{dt}\int\bigg(\rho|u|^4-Ac_\nu\rho\theta|u|^2\bigg)dx+4(\lambda+\mu)\int|\Div u|^2|u|^2dx+4\mu\int|u|^2|\nabla u|^2dx
\\
&\quad+8\mu\int|u|^2|\nabla|u||^2dx+A\int|u|^2Q_udx+A\int|u|^2Q_\omega dx+A\mu_r\int|u|^2|\bar\omega|^2dx
\\
&=4\int P\Div(u|u|^2)dx-8(\lambda+\mu)\int\Div u|u|u\cdot\nabla|u|dx-4\mu_r\int\bar\omega\cdot\curl(u|u|^2)dx
\\
&\quad-2Ac_\nu\int\rho\theta u\cdot\dot{u}dx+A\int P|u|^2\Div udx+A\kappa\int\nabla|u|^2\cdot\nabla\theta dx
\\
&\leq3\mu\int|u|^2|\nabla u|^2dx+\dfrac{C\mu_r^2}{\mu}\int|\bar\omega|^2|u|^2dx+\varepsilon\int\rho|u_t|^2dx+C_{A,\varepsilon}\int\rho|\theta|^2|u|^2dx
\\
&\quad+C_A\|\nabla\theta\|_{L^2}^2-8(\lambda+\mu)\int\Div u|u|u\cdot\nabla|u|dx,
	\end{aligned}
\end{equation}
where, for the term involving $\bar\omega$, we have used $|\curl(u|u|^2)|\leq C|u|^2|\nabla u|$ and Young's inequality to obtain
\begin{equation*}
\begin{aligned}
4\mu_r\left|\int\bar\omega\cdot\curl(u|u|^2)dx\right|\leq\mu\int|u|^2|\nabla u|^2dx+\dfrac{C\mu_r^2}{\mu}\int|u|^2|\bar\omega|^2dx.
\end{aligned}
\end{equation*}
To estimate the term $-8(\lambda+\mu)\int|u|\Div u(u\cdot\nabla|u|)dx$, we follow the argument in \cite{Feireisl_Wen_Zhu} and consider the following two cases.

\textbf{Case 1:} Suppose that $\lambda\leq0$. By Young's inequality, one has
\begin{align*}
	\begin{split}
8(\lambda+\mu)&\bigg|\int\Div u|u|u\cdot\nabla|u|dx\bigg|
\\
&\leq4(\lambda+\mu)\int|\Div u|^2|u|^2dx+4(\lambda+\mu)\int|u|^2|\nabla|u||^2dx.
	\end{split}
\end{align*}
Since $8\mu-4(\lambda+\mu)=4(\mu-\lambda)>0$, both terms on the right-hand side can be absorbed by the corresponding terms on the left-hand side of \eqref{rho_u^4+rho_theta}.

\textbf{Case 2:} Suppose that $\lambda>0$. Applying Young's inequality, we obtain
\begin{equation}\label{u_case2}
	\begin{aligned}[b]
8(\lambda+\mu)&\bigg|\int\Div u|u|u\cdot\nabla|u|dx\bigg|
\\
&\leq\frac{4(\lambda+\mu)^2}{\mu}\int|\Div u|^2|u|^2dx+4\mu\int|u|^2|\nabla|u||^2dx.
	\end{aligned}
\end{equation}
On the other hand, a direct calculation of $Q_u$ gives
\begin{equation}\label{reformulate_Q_u}
	\begin{aligned}[b]
Q_u&=\frac{\mu}{2}|\nabla u+(\nabla u)^T|^2+\lambda|\Div u|^2
\\
&=2\mu\bigg|\frac{\nabla u+(\nabla u)^T}{2}-\frac{1}{3}\Div u\mathbb{I}\bigg|^2+\Big(\lambda+\frac{2}{3}\mu\Big)|\Div u|^2
\\
&\geq\Big(\lambda+\frac{2}{3}\mu\Big)|\Div u|^2\geq0,
	\end{aligned}
\end{equation}
where $\mathbb{I}$ denotes the $3\times3$ identity matrix.

Thus, combining \eqref{rho_u^4+rho_theta}, \eqref{u_case2}, and \eqref{reformulate_Q_u}, we derive
\begin{align*}
	\begin{split}
&\frac{d}{dt}\int\bigg(\rho|u|^4-Ac_\nu\rho\theta|u|^2\bigg)dx+4\mu\int|u|^2|\nabla|u||^2dx+A\int|u|^2Q_\omega dx
\\
&\quad+\mu\int|u|^2|\nabla u|^2dx+\left(A\mu_r-\dfrac{C\mu_r^2}{\mu}\right)\int|u|^2|\bar\omega|^2dx
\\
&\quad+\bigg[4(\lambda+\mu)+A\Big(\lambda+\frac{2}{3}\mu\Big)-\frac{4(\lambda+\mu)^2}{\mu}\bigg]\int|u|^2|\Div u|^2dx
\\
&\leq C_{A,\varepsilon}\int\rho|\theta|^2|u|^2dx+\varepsilon\int\rho|u_t|^2dx+C_A\|\nabla\theta\|_{L^2}^2.
	\end{split}
\end{align*}
It follows from~\eqref{viscosity} and~\eqref{A} that
\begin{align*}
	&A\mu_r-\dfrac{C\mu_r^2}{\mu}\geq\frac{A\mu_r}{2}>0,
	\\
&4(\lambda+\mu)+A\Big(\lambda+\frac{2}{3}\mu\Big)-\frac{4(\lambda+\mu)^2}{\mu}=A\Big(\lambda+\frac{2}{3}\mu\Big)-\frac{4\lambda(\mu+\lambda)}{\mu}\geq0.
\end{align*}

Consequently, in both cases, we have
\begin{equation}\label{summary_u}
	\begin{aligned}[b]
&\frac{d}{dt}\int\bigg(\rho|u|^4-Ac_\nu\rho\theta|u|^2\bigg)dx
+\mu\int|\nabla u|^2|u|^2dx+\frac{A\mu_r}{2}\int|u|^2|\bar\omega|^2dx
+A\int|u|^2Q_\omega dx
\\
&\leq\varepsilon\int\rho|u_t|^2dx+C_{A,\varepsilon}\int\rho|\theta|^2|u|^2dx+C_A\|\nabla\theta\|_{L^2}^2.
	\end{aligned}
\end{equation}
For any $r\in(\frac{3}{2},+\infty]$, the second term on the right-hand side of  \eqref{summary_u} can be
estimated as in \cite{Feireisl_Wen_Zhu}. For completeness, we give the details. By \eqref{Gagliardo1}, H\"older's inequality and Young's inequality, we have
\begin{equation}\label{rho_theta^2_u^2}
	\begin{aligned}[b]
\int\rho|\theta|^2|u|^2dx&\leq C\|\theta\|_{L^r}\|\rho^{\frac{1}{2}}\theta\|_{L^{\frac{2r}{r-1}}}\|\rho^{\frac{1}{2}}|u|^2\|_{L^\frac{2r}{r-1}}
\\
&\leq\delta\bigg(\int|\nabla\theta|^2dx+\int|u|^2|\nabla u|^2dx\bigg)+ C_\delta\|\theta\|_{L^r}^{\frac{2r}{2r-3}}\bigg(\int\rho\theta^2dx+\int\rho|u|^4dx\bigg).
	\end{aligned}
\end{equation}
Here, as $r\to\infty$, $\dfrac{2r}{2r-3}\to1$. Thus, combining \eqref{summary_u}
with \eqref{rho_theta^2_u^2} and choosing $\delta=\dfrac{\mu}{2C_{A,\varepsilon}}$ sufficiently small, we obtain \eqref{rho_u^4_theta}. This completes the proof of Lemma \ref{lem_rho_u^4_theta}.
\end{proof}

\begin{lemma}\label{lem_rho_omega^4_theta}
Under the assumptions of Theorem \ref{thm1.1} and \eqref{bound_condition}, for any sufficiently small $\varepsilon>0$, we have
\begin{equation}\label{rho_omega^4_theta}
\begin{aligned}[b]
&\frac{d}{dt}\int\bigg(\rho|\omega|^4-Bc_\nu\rho\theta|\omega|^2\bigg)dx+(c_0+2c_d)\int|\omega|^2|\nabla\omega|^2dx
\\
&\quad+\frac{B\mu_r}{2}\int|\bar\omega|^2|\omega|^2dx
+\frac{B}{2}\int|\omega|^2Q_udx
\\
&\leq\varepsilon\int\rho|\omega_t|^2dx+C\int|u|^2Q_\omega dx+C_B\int|u|^2|\nabla u|^2dx+C_B\int|\nabla\theta|^2dx
\\
&\quad+C_{B,\varepsilon}\|\theta\|_{L^r}^{\frac{2r}{2r-3}}\int\bigg(\rho\theta^2+\rho|\omega|^4\bigg)dx,
	\end{aligned}
\end{equation}
where the constant $B$ is given by
\begin{align}\label{B}
B=\max\bigg\{\frac{8}{c_a}\bigg(|c_0+c_d-c_a|+\frac{|c_0+c_d-c_a|^2}{c_0+2c_d}\bigg),\, \frac{4C\mu_r}{\mu}\bigg\}.
\end{align}
\end{lemma}
\begin{proof}
Multiplying \eqref{model}$_3$ by $4|\omega|^2\omega$ and integrating by parts over $\mathbb{R}^3$, we obtain
\begin{equation}\label{rho_omega^40}
\begin{aligned}[b]
&\frac{d}{dt}\int\rho|\omega|^4dx+4(c_0+c_d-c_a)\int|\omega|^2|\Div\omega|^2dx+8(c_0+c_d-c_a)\int\Div\omega|\omega|\omega\cdot\nabla|\omega|dx
\\
&\quad+4(c_a+c_d)\int|\omega|^2|\nabla\omega|^2dx+8(c_a+c_d)\int|\omega|^2|\nabla|\omega||^2dx=8\mu_r\int|\omega|^2\omega\cdot\bar\omega dx.
\end{aligned}
\end{equation}
As in the derivation of \eqref{rho_theta}, multiplying \eqref{model}$_4$ by $B|\omega|^2$ and integrating by parts over $\mathbb{R}^3$, we have
\begin{equation}\label{rho_theta_omega}
\begin{aligned}[b]
&B\int|\omega|^2Q_udx+B\int|\omega|^2Q_\omega dx+B\mu_r\int|\omega|^2|\bar\omega|^2dx
\\
&=Bc_\nu\frac{d}{dt}\int\rho\theta|\omega|^2dx-2Bc_\nu\int\rho\theta\omega\cdot\dot{\omega}dx+B\int P|\omega|^2\Div udx+B\kappa\int\nabla|\omega|^2\cdot\nabla\theta dx.
	\end{aligned}
\end{equation}
Adding \eqref{rho_omega^40} and \eqref{rho_theta_omega}, one gets
\begin{equation}\label{rho_omega^41}
\begin{aligned}[b]
&\frac{d}{dt}\int\bigg(\rho|\omega|^4-Bc_\nu\rho\theta|\omega|^2\bigg)dx
+4(c_0+c_d-c_a)\int|\omega|^2|\Div\omega|^2dx
\\
&\quad
+8(c_0+c_d-c_a)\int\Div\omega|\omega|\omega\cdot\nabla|\omega|dx+4(c_a+c_d)\int|\omega|^2|\nabla\omega|^2dx
\\
&\quad+8(c_a+c_d)\int|\omega|^2|\nabla|\omega||^2dx+B\int|\omega|^2Q_udx+B\int|\omega|^2Q_\omega dx+B\mu_r\int|\omega|^2|\bar\omega|^2dx
\\
&=8\mu_r\int|\omega|^2\omega\cdot\bar\omega dx-2Bc_\nu\int\rho\theta\omega\cdot\dot{\omega}dx+B\int P|\omega|^2\Div udx+B\kappa\int\nabla|\omega|^2\cdot\nabla\theta dx.
\end{aligned}
\end{equation}
On the other hand, taking $\varphi=|\omega|^2$ and $v=\omega$ in~\eqref{weight_Hodge} and using
$\omega\cdot\nabla\omega=\frac{1}{2}\nabla|\omega|^2-\omega\times\curl\omega$, we obtain
\begin{equation*}
\begin{aligned}[b]
\int|\omega|^2|\nabla\omega|^2dx=&\int|\omega|^2|\Div\omega|^2dx+\int|\omega|^2|\curl\omega|^2dx+2\int\Div\omega|\omega|\omega\cdot\nabla|\omega|dx
\\
&+2\int|\omega|\nabla|\omega|\cdot(\omega\times\curl\omega)dx-2\int|\omega|^2|\nabla|\omega||^2dx,
\end{aligned}
\end{equation*}
which enables us to rewrite \eqref{rho_omega^41} as
\begin{equation}\label{rho_omega^4+rho_theta}
	\begin{aligned}[b]
&\frac{d}{dt}\int\bigg(\rho|\omega|^4-Bc_\nu\rho\theta|\omega|^2\bigg)dx
-4(c_0-c_a+c_d)\int|\omega|^2|\curl\omega|^2dx
\\
&\quad
+4(c_0+2c_d)\int|\omega|^2|\nabla\omega|^2dx+8(c_0+2c_d)\int|\omega|^2|\nabla|\omega||^2dx
\\
&\quad+B\int|\omega|^2Q_udx+B\int|\omega|^2Q_\omega dx+B\mu_r\int|\omega|^2|\bar\omega|^2dx
\\
&=8\mu_r\int|\omega|^2\omega\cdot\bar\omega dx+8(c_0-c_a+c_d)\int|\omega|\nabla|\omega|\cdot(\omega\times\curl\omega)dx
\\
&\quad-2Bc_\nu\int\rho\theta\omega\cdot\dot{\omega}dx+B\int P|\omega|^2\Div udx+B\kappa\int\nabla|\omega|^2\cdot\nabla\theta dx
\\
&\triangleq \sum_{i=1}^5I_i.
	\end{aligned}
\end{equation}
To estimate the terms on the right-hand side of~\eqref{rho_omega^4+rho_theta}, we first use \eqref{Q_u} and integrate by parts to obtain
\begin{equation}\label{omega_Q_u}
	\begin{aligned}[b]
\int|\omega|^2Q_udx&=\lambda\int|\omega|^2|\Div u|^2dx+\mu\int|\omega|^2|\nabla u|^2dx+\mu\int|\omega|^2\partial_ju_i\partial_iu_j dx
\\
&=(\lambda+\mu)\int|\omega|^2|\Div u|^2dx+\mu\int|\omega|^2|\nabla u|^2dx
\\
&\quad+\mu\int\nabla|\omega|^2\cdot(u\Div u-u\cdot\nabla u)dx.
	\end{aligned}
\end{equation}
Similarly, using \eqref{Q_omega} and integrating by parts, we get
\begin{equation}\label{u_Q_omega}
	\begin{aligned}[b]
\int|u|^2Q_\omega dx&=c_d\int|u|^2|\nabla\omega|^2dx+c_d\int|u|^2\partial_j\omega_i\partial_i\omega_jdx
\\
&\quad+c_a\int|u|^2|\curl\omega|^2dx+c_0\int|u|^2|\Div\omega|^2dx
\\
&=(c_d+c_0)\int|u|^2|\Div\omega|^2dx+c_d\int|u|^2|\nabla\omega|^2dx
\\
&\quad+c_a\int|u|^2|\curl\omega|^2dx+c_d\int\nabla|u|^2\cdot(\omega\Div\omega-\omega\cdot\nabla\omega)dx,
	\end{aligned}
\end{equation}
where we have used $|\curl\omega|^2=|\nabla\omega|^2-\nabla\omega:(\nabla\omega)^T$ in the first equality. Next, combining \eqref{omega_Q_u} and \eqref{u_Q_omega} with \eqref{viscosity} and Young's inequality, we
obtain
\begin{equation}\label{omega_nabla_u}
\begin{aligned}[b]
\int|\omega|^2|\nabla u|^2dx&\leq\frac{1}{\mu}\int|\omega|^2Q_udx+C\left|\int\nabla|\omega|^2\cdot(u\Div u-u\cdot\nabla u)dx\right|
\\
&\leq\frac{1}{\mu}\int|\omega|^2Q_udx+\delta\int|\omega|^2|\nabla\omega|^2dx+C_\delta\int|u|^2|\nabla u|^2dx
\end{aligned}
\end{equation}
and 
\begin{equation}\label{u_nabla_omega}
\begin{aligned}[b]
	\int|u|^2|\nabla\omega|^2dx&\leq\frac{1}{c_d}\int|u|^2Q_\omega dx+C\left|\int\nabla|u|^2\cdot(\omega\Div\omega-\omega\cdot\nabla\omega)dx\right|
	\\
	&\leq\frac{1}{c_d}\int|u|^2Q_\omega dx+\delta\int|\omega|^2|\nabla\omega|^2dx+C_\delta\int|u|^2|\nabla u|^2dx.
\end{aligned}
\end{equation}
We now estimate $I_i$ separately. First, by \eqref{omega_nabla_u} and Young's inequality, we have
\begin{equation}\label{I_1}
	\begin{aligned}[b]
I_1&=8\mu_r\bigg(\int|\omega|^2\omega\cdot\curl udx-2\int|\omega|^4dx\bigg)
\\
&\leq8\mu_r\bigg(\frac{1}{2}\int|\omega|^2|\curl u|^2dx-\frac{3}{2}\int|\omega|^4dx\bigg)
\\
&\leq\frac{C\mu_r}{\mu}\int|\omega|^2Q_udx+C\delta\int|\omega|^2|\nabla\omega|^2dx
\\
&\quad+C_\delta\int|u|^2|\nabla u|^2dx-12\mu_r\int|\omega|^4dx.
\end{aligned}
\end{equation}
For $I_2$, it follows from \eqref{viscosity} and Young's inequality that
\begin{align}\label{I_2}
|I_2|\leq4(c_0+2c_d)\int|\omega|^2|\nabla|\omega||^2dx+\frac{4(c_0+c_d-c_a)^2}{c_0+2c_d}\int|\omega|^2|\curl\omega|^2dx.
\end{align}
For $I_3$, using \eqref{bound_condition}, \eqref{u_nabla_omega}, and Young's inequality, we obtain
\begin{equation}\label{I_3}
\begin{aligned}[b]
|I_3|&\leq 2Bc_\nu\bigg|\int\rho\theta\omega\cdot\omega_tdx\bigg|+2Bc_\nu\bigg|\int\rho\theta\omega\cdot(u\cdot\nabla\omega)dx\bigg|
\\
&\leq\varepsilon\int\rho|\omega_t|^2dx+C\int|u|^2|\nabla\omega|^2dx+C_{B,\varepsilon}\int\rho\theta^2|\omega|^2dx
\\
&\leq\varepsilon\int\rho|\omega_t|^2dx+C\int|u|^2Q_\omega dx+C\delta\int|\omega|^2|\nabla\omega|^2dx
\\
&\quad+C_\delta\int|u|^2|\nabla u|^2dx+C_{B,\varepsilon}\int\rho\theta^2|\omega|^2dx.
\end{aligned}
\end{equation}
Next, by \eqref{omega_nabla_u} and Young's inequality, we have
\begin{equation}\label{I_4}
	\begin{aligned}[b]
	|I_4|&\leq BC\int\rho\theta|\omega|^2|\nabla u|dx
	\\
	&\leq\frac{B\mu}{4}\int|\omega|^2|\nabla u|^2dx+C_{B}\int\rho\theta^2|\omega|^2dx
	\\
	&\leq \frac{B}{4}\int|\omega|^2Q_udx+\frac{B\mu\delta}{4}\int|\omega|^2|\nabla\omega|^2dx
	\\
	&\quad+C_{B,\delta}\int|u|^2|\nabla u|^2dx+C_{B}\int\rho\theta^2|\omega|^2dx.
	\end{aligned}
\end{equation}
For $I_5$, a direct application of Young's inequality yields
\begin{align}\label{I_5}
|I_5|\leq\frac{c_0+2c_d}{2}\int|\omega|^2|\nabla\omega|^2dx+C_B\int|\nabla\theta|^2dx.
\end{align}
On the other hand, a direct calculation of $Q_\omega$ gives
\begin{equation}\label{reformulate_Q_omega}
	\begin{aligned}[b]
Q_\omega&=c_d\Big(|\nabla\omega|^2+\nabla\omega:(\nabla\omega)^T\Big)+c_a|\curl\omega|^2+c_0|\Div\omega|^2
\\
&=2c_d\bigg|\frac{\nabla\omega+(\nabla\omega)^T}{2}-\frac{1}{3}\Div\omega\mathbb{I}\bigg|^2+c_a|\curl\omega|^2+\bigg(c_0+\frac{2}{3}c_d\bigg)|\Div\omega|^2
\\
&\geq c_a|\curl\omega|^2\geq0.
	\end{aligned}
\end{equation}

Substituting \eqref{I_1}-\eqref{I_5} into \eqref{rho_omega^4+rho_theta},
using \eqref{reformulate_Q_omega}, and choosing $\delta$ sufficiently small, we obtain
\begin{equation}\label{new_rho_omega^4+rho_theta}
	\begin{aligned}[b]
&\frac{d}{dt}\int\bigg(\rho|\omega|^4-Bc_\nu\rho\theta|\omega|^2\bigg)dx
+4(c_0+2c_d)\int|\omega|^2|\nabla|\omega||^2dx
\\
&\quad+3(c_0+2c_d)\int|\omega|^2|\nabla\omega|^2dx+12\mu_r\int|\omega|^4dx
\\
&\quad+\frac{B}{2}\int|\omega|^2Q_\omega dx+B\mu_r\int|\omega|^2|\bar\omega|^2dx+\bigg(\frac{3B}{4}-\frac{C\mu_r}{\mu}\bigg)\int|\omega|^2Q_udx
\\
&\quad+\bigg[\frac{c_aB}{2}-4|c_0+c_d-c_a|-\frac{4(c_0+c_d-c_a)^2}{c_0+2c_d}\bigg]\int|\omega|^2|\curl\omega|^2dx
\\
&\leq\varepsilon\int\rho|\omega_t|^2dx+C\int|u|^2Q_\omega dx+C_B\int|u|^2|\nabla u|^2dx
\\
&\quad +C_B\int|\nabla\theta|^2dx+C_{B,\varepsilon}\int\rho\theta^2|\omega|^2dx.
	\end{aligned}
\end{equation}
It follows readily from \eqref{B} that
\begin{align*}
\begin{split}
	&\frac{3B}{4}-\frac{C\mu_r}{\mu}\geq \frac{B}{2}>0,
	\\
&\frac{c_aB}{2}-4|c_0+c_d-c_a|-\frac{4(c_0+c_d-c_a)^2}{c_0+2c_d}\geq0.
\end{split}
\end{align*}
Finally, as in the derivation of \eqref{rho_theta^2_u^2}, we
use \eqref{Gagliardo1}, \eqref{bound_condition}, and H\"older's inequality to obtain
\begin{equation}\label{rho_theta^2_omega^2}
	\begin{aligned}[b]
&\int\rho|\theta|^2|\omega|^2dx\leq C\|\theta\|_{L^r}\|\rho^{\frac{1}{2}}\theta\|_{L^{\frac{2r}{r-1}}}\|\rho^{\frac{1}{2}}|\omega|^2\|_{L^\frac{2r}{r-1}}
\\
&\leq C\|\theta\|_{L^r}\left(\int\rho\theta^2dx\right)^{\frac{2r-3}{4r}}\left(\int\rho|\omega|^4dx\right)^{\frac{2r-3}{4r}}\left(\int|\nabla\theta|^2dx\right)^\frac{3}{4r}\left(\int|\omega|^2|\nabla\omega|^2dx\right)^\frac{3}{4r}
\\
&\leq C\|\theta\|_{L^r}\bigg(\int\rho\theta^2dx+\int\rho|\omega|^4dx\bigg)^\frac{2r-3}{2r}\bigg(\int|\nabla\theta|^2dx+\int|\omega|^2|\nabla\omega|^2dx\bigg)^{\frac{3}{2r}}
\\
&\leq\delta\bigg(\int|\nabla\theta|^2dx+\int|\omega|^2|\nabla\omega|^2dx\bigg)+ C_\delta\|\theta\|_{L^r}^{\frac{2r}{2r-3}}\bigg(\int\rho\theta^2dx+\int\rho|\omega|^4dx\bigg).
	\end{aligned}
\end{equation}
Substituting \eqref{rho_theta^2_omega^2} into \eqref{new_rho_omega^4+rho_theta}, choosing $\delta$ sufficiently small, and using \eqref{viscosity}, we arrive at \eqref{rho_omega^4_theta}. This completes the proof of Lemma \ref{lem_rho_omega^4_theta}.
\end{proof}

\begin{lemma}\label{lem_rho_theta^2}
	Under the assumptions of Theorem~\ref{thm1.1} and~\eqref{bound_condition}, for any sufficiently small $\varepsilon>0$, we have
\begin{equation}\label{rho_theta^2}
\begin{aligned}[b]
&c_\nu\frac{d}{dt}\int\rho\theta^2dx+\kappa\int|\nabla\theta|^2dx
\\
&\leq\varepsilon\Big(\|\rho^{\frac{1}{2}}u_t\|_{L^2}^2+\|\rho^{\frac{1}{2}}\omega_t\|_{L^2}^2+\int|u|^2|\nabla u|^2dx+\int|\omega|^2|\nabla\omega|^2dx+\int|u|^2Q_\omega dx\Big)
\\
&\quad+C_\varepsilon\|\theta\|_{L^r}^{\frac{2r}{2r-3}}\bigg(\int\rho\theta^2dx+\|\nabla u\|_{L^2}^2+\|\nabla\omega\|_{L^2}^2+\|\bar\omega\|_{L^2}^2\bigg).
\end{aligned}
\end{equation}
\end{lemma}
\begin{proof}
Multiplying \eqref{model}$_4$ by $2\theta$ and integrating by parts over $\mathbb{R}^3$, we obtain
\begin{equation}\label{rho_theta^20}
	\begin{aligned}[b]
&c_\nu\frac{d}{dt}\int\rho\theta^2dx+2\kappa\int|\nabla\theta|^2dx
\\
&=-2\int P\theta\Div udx+2\int\theta Q_udx+2\int\theta Q_\omega dx+2\mu_r\int\theta|\bar\omega|^2dx
\\
&=-\frac{2R}{2\mu+\lambda}\int\rho\theta^2Fdx-\frac{2R^2}{2\mu+\lambda}\int\rho^2\theta^3dx+2\int\theta Q_udx+2\int\theta Q_\omega dx+2\mu_r\int\theta|\bar\omega|^2dx
\\
&\leq C\int\rho\theta^2|F|dx+C\int\theta|\nabla u|^2dx+C\int\theta|\nabla\omega|^2dx+C\int\theta|\bar\omega|^2dx
\\
&\triangleq\sum_{i=1}^4{II}_i.
\end{aligned}
\end{equation}
For ${II}_1$, using \eqref{Gagliardo1}, \eqref{nabla_F_L^2}, \eqref{bound_condition}, and Young's inequality as in \cite{Feireisl_Wen_Zhu}, we have
\begin{align}\label{II_1}
{II}_1\leq\varepsilon\left(\|\nabla\theta\|_{L^2}^2+\|\rho^{\frac{1}{2}}u_t\|_{L^2}^2+\int|u|^2|\nabla u|^2dx\right)+C_\varepsilon\|\theta\|_{L^r}^{\frac{2r}{2r-3}}\left(\int\rho\theta^2dx+\|\nabla u\|_{L^2}^2\right).
\end{align}
For ${II}_2$, it follows from \eqref{Gagliardo1}, \eqref{nabla_u_L^6}, \eqref{u_nabla_omega}, and Young's inequality that
\begin{equation}\label{II_2}
	\begin{aligned}[b]
{II}_2&\leq C\|\theta\|_{L^r}\|\nabla u\|_{L^2}^{\frac{2r-3}{r}}\|\nabla u\|_{L^6}^\frac{3}{r}
\\
&\leq C\|\theta\|_{L^r}\|\nabla u\|_{L^2}^{\frac{2r-3}{r}}\bigg(\|\nabla\theta\|_{L^2}^2+\|\rho^{\frac{1}{2}}u_t\|_{L^2}^2+\|\rho^{\frac{1}{2}}\omega_t\|_{L^2}^2
\\
&\quad+\int|u|^2|\nabla u|^2dx+\int|\omega|^2|\nabla\omega|^2dx+\int|u|^2Q_\omega dx\bigg)^{\frac{3}{2r}}
\\
&\leq\varepsilon\bigg(\|\nabla\theta\|_{L^2}^2+\|\rho^{\frac{1}{2}}u_t\|_{L^2}^2+\|\rho^{\frac{1}{2}}\omega_t\|_{L^2}^2
\\
&\quad +\int|u|^2|\nabla u|^2dx+\int|\omega|^2|\nabla\omega|^2dx+\int|u|^2Q_\omega dx\bigg)
\\
&\quad+C_\varepsilon\|\theta\|_{L^r}^\frac{2r}{2r-3}\|\nabla u\|_{L^2}^2.
\end{aligned}
\end{equation}
Proceeding as in \eqref{II_2} and using \eqref{Gagliardo1}, \eqref{nabla_curl_u_L^2}, \eqref{u_nabla_omega}, and Young's inequality, we derive
\begin{equation}\label{II_3_II_4}
	\begin{aligned}[b]
	{II}_3+{II}_4&\leq\varepsilon\bigg(\|\rho^\frac{1}{2}u_t\|_{L^2}^2+\|\rho^{\frac{1}{2}}\omega_t\|_{L^2}^2
	\\
	&\quad+\int|u|^2|\nabla u|^2dx+\int|\omega|^2|\nabla\omega|^2dx+\int|u|^2Q_\omega dx\bigg)
	\\
	&\quad+C_\varepsilon\|\theta\|_{L^r}^\frac{2r}{2r-3}\left(\|\nabla\omega\|_{L^2}^2+\|\bar\omega\|_{L^2}^2\right).
\end{aligned}
\end{equation}
Putting \eqref{II_1}-\eqref{II_3_II_4} into \eqref{rho_theta^20} and choosing
$\varepsilon\leq\dfrac{\kappa}{2}$, we obtain \eqref{rho_theta^2}. This completes the proof of Lemma \ref{lem_rho_theta^2}.
\end{proof}
\begin{lemma}\label{lem_dissipation_estimates}
Under the assumptions of Theorem \ref{thm1.1} and \eqref{bound_condition}, we have
\begin{equation}\label{dissipation_estimates}
	\begin{aligned}[b]
&\frac{d}{dt}\bigg[\mu\int|\nabla u|^2dx+(\lambda+\mu)\int|\Div u|^2dx+(c_0+2c_d)\int|\Div\omega|^2dx
\\
&\quad+(c_a+c_d)\int|\curl\omega|^2dx+\mu_r\int|\bar\omega|^2dx-2\int P\Div udx
\\
&\quad+\frac{1}{2\mu+\lambda}\int P^2dx\bigg]+\frac{1}{2}\int\rho|u_t|^2dx+\frac{1}{2}\int\rho|\omega_t|^2dx
\\
&\leq C\bigg(\int|\nabla\theta|^2dx+\int|u|^2|\nabla u|^2dx+\int|\omega|^2|\nabla\omega|^2dx+\int|\bar\omega|^2|u|^2dx
\\
&\quad+\int|\omega|^2Q_udx+\int|u|^2Q_\omega dx\bigg)
+C\|\theta\|_{L^r}^{\frac{2r}{2r-3}}\bigg(\int\rho\theta^2dx+\int\rho|u|^4dx+\int\rho|\omega|^4dx\bigg).
	\end{aligned}
\end{equation}
\end{lemma}
\begin{proof}
Multiplying \eqref{model}$_2$ and \eqref{model}$_3$ by $2u_t$ and $2\omega_t$, respectively, integrating by parts over $\mathbb{R}^3$, and adding the resulting identities, we have
\begin{equation}\label{dissipation_estimates_0}
\begin{aligned}[b]
&\frac{d}{dt}\bigg[\mu\int|\nabla u|^2dx+(\lambda+\mu)\int|\Div u|^2dx+(c_0+2c_d)\int|\Div \omega|^2dx
\\
&\quad+(c_a+c_d)\int|\curl\omega|^2dx+\mu_r\int|\bar\omega|^2dx\bigg]+2\int\rho|u_t|^2dx+2\int\rho|\omega_t|^2dx
\\
&=2\int P\Div u_tdx-2\int\rho u\cdot\nabla u\cdot u_tdx-2\int\rho u\cdot\nabla\omega\cdot\omega_tdx
\\
&\leq2\int P\Div u_tdx+\int\rho|u_t|^2dx+\int\rho|\omega_t|^2dx+C\int|u|^2|\nabla u|^2dx
\\
&\quad+C\int|\omega|^2|\nabla\omega|^2dx+C\int|u|^2Q_\omega dx,
\end{aligned}
\end{equation}
where we have used Young's inequality, \eqref{effective_viscous_flux}, \eqref{bound_condition}, \eqref{u_nabla_omega}, and the identity
\begin{align*}
\int|\nabla\omega|^2dx=\int|\Div\omega|^2dx+\int|\curl\omega|^2dx.
\end{align*}
For the first term on the right-hand side of \eqref{dissipation_estimates_0}, it follows from \eqref{effective_viscous_flux} that
\begin{equation}\label{the_first_term}
2\int P\Div u_tdx=\frac{d}{dt}\bigg(2\int P\Div udx-\frac{1}{2\mu+\lambda}\int P^2dx\bigg)-\frac{2}{2\mu+\lambda}\int P_tFdx.
\end{equation}
On the other hand, by \eqref{model}$_1$ and \eqref{model}$_4$, we have
\begin{align}\label{P_t}
P_t=-\Div(Pu)+\frac{R\kappa}{c_\nu}\Delta\theta-\frac{R}{c_\nu}(P\Div u-Q_u-Q_\omega-\mu_r|\bar\omega|^2).
\end{align}
Hence, we obtain
\begin{equation}\label{P_tF}
\begin{aligned}[b]
-\int P_tFdx&=-\int Pu\cdot\nabla Fdx+\frac{R\kappa}{c_\nu}\int \nabla F\cdot\nabla\theta dx+\frac{R}{c_\nu}\int F(P\Div u-Q_u)dx
\\
&\quad-\frac{R}{c_\nu}\int FQ_\omega dx-\frac{R\mu_r}{c_\nu}\int F|\bar\omega|^2dx.
\end{aligned}
\end{equation}
Using \eqref{model}$_2$ and integrating by parts, we can rewrite the third term on the right-hand side of \eqref{P_tF} as
\begin{equation}\label{third_term}
\begin{aligned}[b]
&\frac{R}{c_\nu}\int F(P\Div u-Q_u)dx=-\frac{R}{c_\nu}\int Pu\cdot\nabla Fdx-\frac{R}{c_\nu}\int Fu\cdot\nabla Pdx
\\
&\quad-\frac{R}{c_\nu}\int F\Big[\mu\big(\nabla u+(\nabla u)^T\big)+\lambda\Div u\mathbb{I}\Big]:\nabla udx
\\
&=-\frac{R}{c_\nu}\int Pu\cdot\nabla Fdx-\frac{R}{c_\nu}\int Fu\cdot\nabla Pdx+\frac{R\mu}{c_\nu}\int\big[\nabla u+(\nabla u)^T\big]:\nabla F\otimes udx
\\
&\quad +\frac{R\lambda}{c_\nu}\int u\cdot\nabla F\Div udx+\frac{R}{c_\nu}\int Fu\cdot\left[\mu\Delta u+(\lambda+\mu)\nabla\Div u\right]dx
\\
&=-\frac{R}{c_\nu}\int Pu\cdot\nabla Fdx
+\frac{R\mu}{c_\nu}\int\big[\nabla u+(\nabla u)^T\big]:\nabla F\otimes udx+\frac{R\lambda}{c_\nu}\int u\cdot\nabla F\Div udx
\\
&\quad +\frac{R}{c_\nu}\int F\rho\dot{u}\cdot udx+\frac{R\mu_r}{c_\nu}\int Fu\cdot\curl\bar\omega dx.
\end{aligned}
\end{equation}
Similarly, using \eqref{model}$_3$ and integrating by parts, we can rewrite the fourth term on the right-hand side of \eqref{P_tF} as
\begin{equation}\label{forth_term}
\begin{aligned}[b]
&-\frac{R}{c_\nu}\int FQ_\omega dx=-\frac{R}{c_\nu}\int F\Big[(c_a+c_d)\nabla\omega+(c_d-c_a)(\nabla\omega)^T+c_0\Div\omega\mathbb{I}\Big]:\nabla\omega dx
\\
&=\frac{R}{c_\nu}\int\Big[(c_a+c_d)\nabla\omega+(c_d-c_a)(\nabla\omega)^T\Big]:(\omega\otimes\nabla F) dx
+\frac{Rc_0}{c_\nu}\int\omega\cdot\nabla F\Div\omega dx
\\
&\quad+\frac{R}{c_\nu}\int F\omega\cdot\Big[(c_d+c_a)\Delta\omega+(c_0+c_d-c_a)\nabla\Div\omega\Big]dx
\\
&=\frac{R}{c_\nu}\int\Big[(c_a+c_d)\nabla\omega+(c_d-c_a)(\nabla\omega)^T\Big]:(\omega\otimes\nabla F) dx
+\frac{Rc_0}{c_\nu}\int\omega\cdot\nabla F\Div\omega dx
\\
&\quad+\frac{R}{c_\nu}\int F\rho\dot\omega\cdot\omega dx-\frac{2R\mu_r}{c_\nu}\int F\bar\omega\cdot\omega dx.
\end{aligned}
\end{equation}
Substituting \eqref{third_term} and \eqref{forth_term} into \eqref{P_tF} and utilizing the identity
\begin{equation*}
\begin{aligned}
\int F(u\cdot\curl\bar\omega-2\bar\omega\cdot\omega-|\bar\omega|^2)dx&=\int\Big[\bar\omega\cdot(\nabla F\times u)+F\bar\omega\cdot\curl u-2F\bar\omega\cdot\omega-F|\bar\omega|^2\Big]dx
\\
&=\int\bar\omega\cdot(\nabla F\times u)dx,
\end{aligned}
\end{equation*}
we get
\begin{equation}\label{P_tF1}
	\begin{aligned}[b]
-\int P_tFdx&=-\bigg(1+\frac{R}{c_\nu}\bigg)\int Pu\cdot\nabla Fdx+\frac{R\kappa}{c_\nu}\int\nabla F\cdot\nabla\theta dx
\\
&\quad +\frac{R\mu}{c_\nu}\int\big[\nabla u+(\nabla u)^T\big]:\nabla F\otimes udx+\frac{R\lambda}{c_\nu}\int u\cdot\nabla F\Div udx
\\
&\quad +\frac{R}{c_\nu}\int F\rho\dot{u}\cdot udx+\frac{R}{c_\nu}\int\Big[(c_a+c_d)\nabla\omega+(c_d-c_a)(\nabla\omega)^T\Big]:(\omega\otimes\nabla F) dx
\\
&\quad+\frac{Rc_0}{c_\nu}\int\omega\cdot\nabla F\Div\omega dx+\frac{R}{c_\nu}\int F\rho\dot\omega\cdot\omega dx+\frac{R\mu_r}{c_\nu}\int\bar\omega\cdot(\nabla F\times u)dx
\\
&\triangleq\sum_{i=1}^{9}{III}_i.
	\end{aligned}
\end{equation}
For ${III}_i,~i=1,\cdots,5$, using \eqref{nabla_F_L^2}, \eqref{bound_condition}, \eqref{rho_theta^2_u^2}, and Young's inequality, we deduce as in \cite{Feireisl_Wen_Zhu} that
\begin{equation}\label{III_1_5}
\begin{aligned}[b]
\sum_{i=1}^{5}|{III}_i|&\leq\frac{2\mu+\lambda}{8}\|\rho^{\frac{1}{2}}u_t\|_{L^2}^2+C\bigg(\int|u|^2|\nabla u|^2dx+\int|\nabla\theta|^2dx\bigg)
\\
&\quad+C\|\theta\|_{L^r}^{\frac{2r}{2r-3}}\bigg(\int\rho\theta^2dx+\int\rho|u|^4dx\bigg).
\end{aligned}
\end{equation}
Next, for ${III}_6$, ${III}_7$, and ${III}_9$, it follows from \eqref{nabla_F_L^2}, \eqref{bound_condition}, and Young's inequality that
\begin{equation}\label{III_6_7_9}
	\begin{aligned}[b]
&|{III}_6|+|{III}_7|+|{III}_9|
\\
&\leq\frac{2\mu+\lambda}{8}\|\rho^{\frac{1}{2}}u_t\|_{L^2}^2+C\bigg(\int|\omega|^2|\nabla\omega|^2dx+\int|u|^2|\nabla u|^2dx+\int|u|^2|\bar\omega|^2dx\bigg).
\end{aligned}
\end{equation}
For ${III}_8$, by \eqref{effective_viscous_flux}, \eqref{bound_condition}, \eqref{u_nabla_omega}, \eqref{omega_nabla_u}, \eqref{rho_theta^2_omega^2}, and Young's inequality, we have
\begin{equation}\label{III_8}
	\begin{aligned}[b]
|{III}_8|&\leq\frac{2\mu+\lambda}{4}\|\rho^{\frac{1}{2}}\omega_t\|_{L^2}^2+C\int|u|^2|\nabla\omega|^2dx+C\int\rho P^2|\omega|^2dx+C\int\rho |\Div u|^2|\omega|^2dx
\\
&\leq\frac{2\mu+\lambda}{4}\|\rho^{\frac{1}{2}}\omega_t\|_{L^2}^2+C\int|u|^2|\nabla\omega|^2dx+C\int|\omega|^2|\nabla u|^2dx+C\int\rho\theta^2|\omega|^2dx
\\
&\leq\frac{2\mu+\lambda}{4}\|\rho^{\frac{1}{2}}\omega_t\|_{L^2}^2+C\bigg(\int|u|^2|\nabla u|^2dx+\int|\omega|^2|\nabla\omega|^2dx+\int|\nabla\theta|^2dx
\\
&\quad+\int|u|^2Q_\omega dx+\int|\omega|^2Q_udx\bigg)+C\|\theta\|_{L^r}^{\frac{2r}{2r-3}}\bigg(\int\rho\theta^2dx+\int\rho|\omega|^4dx\bigg).
	\end{aligned}
\end{equation}
Substituting \eqref{III_1_5}-\eqref{III_8} into \eqref{P_tF1}, we obtain
\begin{equation}\label{P_tF2}
\begin{aligned}[b]
\bigg|\int P_tFdx\bigg|&\leq\frac{2\mu+\lambda}{4}\bigg(\|\rho^{\frac{1}{2}}u_t\|_{L^2}^2+\|\rho^{\frac{1}{2}}\omega_t\|_{L^2}^2\bigg)
\\
&\quad +C\bigg(\int|\omega|^2|\nabla\omega|^2dx+\int|u|^2|\nabla u|^2dx+\int|u|^2|\bar\omega|^2dx\bigg)
\\
&\quad+C\bigg(\int|\nabla\theta|^2dx+\int|u|^2Q_\omega dx+\int|\omega|^2Q_udx\bigg)
\\
&\quad+C\|\theta\|_{L^r}^{\frac{2r}{2r-3}}\bigg(\int\rho\theta^2dx+\int\rho|u|^4dx+\int\rho|\omega|^4dx\bigg).
\end{aligned}
\end{equation}
Finally, substituting \eqref{the_first_term} and \eqref{P_tF2} into \eqref{dissipation_estimates_0} yields \eqref{dissipation_estimates}. This completes the proof of Lemma \ref{lem_dissipation_estimates}.
\end{proof}
\begin{lemma}\label{lem_theta^2+u^4+omega^4+nablau+nablaomega}
Under the assumptions of Theorem \ref{thm1.1} and \eqref{bound_condition}, for any $T\in(0,T^*)$, we have
\begin{equation}\label{theta^2+u^4+omega^4+nablau+nablaomega}
\begin{aligned}[b]
&\sup_{0\leq t\leq T}\int\bigg(\rho\theta^2+\rho|u|^4+\rho|\omega|^4+|\nabla u|^2+|\nabla\omega|^2+|\bar\omega|^2\bigg)dx
\\
&+\int_0^T\int\bigg(\rho|u_t|^2+\rho|\omega_t|^2+|u|^2|\nabla u|^2+|\omega|^2|\nabla\omega|^2+|\bar\omega|^2|u|^2+|\bar\omega|^2|\omega|^2\bigg)dxdt
\\
&+\int_0^T\int\bigg(|\nabla\theta|^2+|u|^2Q_\omega+|\omega|^2Q_u\bigg)dxdt\leq C.
\end{aligned}
\end{equation}
\end{lemma}
\begin{proof}
Multiplying \eqref{rho_u^4_theta}, \eqref{rho_omega^4_theta}, and \eqref{rho_theta^2} by sufficiently large positive constants $K_u$, $K_\omega$, and $K_\theta$, respectively, and adding these inequalities to \eqref{dissipation_estimates}, we obtain
\begin{equation}\label{K_u+K_omega+K_theta}
\begin{aligned}[b]
&\frac{d}{dt}H+\frac{\mu K_u}{2}\int|u|^2|\nabla u|^2dx+\frac{A\mu_rK_u}{2}\int|\bar\omega|^2|u|^2dx+\frac{AK_u}{2}\int|u|^2Q_\omega dx
\\
&\quad+(c_0+2c_d)K_\omega\int|\omega|^2|\nabla\omega|^2dx+\frac{B\mu_rK_\omega}{2}\int|\bar\omega|^2|\omega|^2dx+\frac{BK_\omega}{2}\int|\omega|^2Q_udx
\\
&\quad+\kappa K_\theta\int|\nabla\theta|^2dx+\frac{1}{2}\int\rho|u_t|^2dx+\frac{1}{2}\int\rho|\omega_t|^2dx
\\
&\leq\varepsilon K_u\int\rho|u_t|^2dx+C_A K_u\int|\nabla\theta|^2dx+C_{A,\varepsilon} K_u\|\theta\|_{L^r}^\frac{2r}{2r-3}\bigg(\int\rho\theta^2dx+\int\rho|u|^4dx\bigg)
\\
&\quad+\varepsilon K_\omega\int\rho|\omega_t|^2dx+CK_\omega\int|u|^2Q_\omega dx+C_BK_\omega\int|u|^2|\nabla u|^2dx
\\
&\quad+C_BK_\omega\int|\nabla\theta|^2dx+C_{B,\varepsilon}K_\omega\|\theta\|_{L^r}^\frac{2r}{2r-3}\bigg(\int\rho\theta^2dx+\int\rho|\omega|^4dx\bigg)
\\
&\quad+\varepsilon K_\theta\bigg(\int\rho|u_t|^2dx+\int\rho|\omega_t|^2dx
+\int|u|^2|\nabla u|^2dx+\int|\omega|^2|\nabla\omega|^2dx+\int|u|^2Q_\omega dx\bigg)
\\
&\quad+C_\varepsilon K_\theta\|\theta\|_{L^r}^\frac{2r}{2r-3}\bigg(\int\rho\theta^2dx+\|\nabla u\|_{L^2}^2+\|\nabla\omega\|_{L^2}^2+\|\bar\omega\|_{L^2}^2 \bigg)
\\
&\quad+C\bigg(\int|\nabla\theta|^2dx+\int|u|^2|\nabla u|^2dx+\int|\omega|^2|\nabla\omega|^2dx+\int|\omega|^2Q_udx+\int|u|^2Q_\omega dx\bigg)
\\
&\quad+C\int|\bar\omega|^2|u|^2dx+C\|\theta\|_{L^r}^\frac{2r}{2r-3}\bigg(\int\rho\theta^2dx+\int\rho|u|^4dx+\int\rho|\omega|^4dx\bigg),
\end{aligned}
\end{equation}
where
\begin{equation}\label{H}
\begin{aligned}[b]
H&=K_u\int\bigg(\rho|u|^4-Ac_\nu\rho\theta|u|^2\bigg)dx+K_\omega\int\bigg(\rho|\omega|^4-Bc_\nu\rho\theta|\omega|^2\bigg)dx
\\
&\quad+c_\nu K_\theta\int\rho\theta^2dx+\mu\int|\nabla u|^2dx+(\lambda+\mu)\int|\Div u|^2dx+(c_0+2c_d)\int|\Div\omega|^2dx
\\
&\quad+(c_a+c_d)\int|\curl\omega|^2dx+\mu_r\int|\bar\omega|^2dx-2\int P\Div udx+\frac{1}{2\mu+\lambda}\int P^2dx.
\end{aligned}
\end{equation}
By \eqref{bound_condition}, \eqref{viscosity}, and Young's inequality, $H$ satisfies
\begin{equation}\label{H_low_bound}
\begin{aligned}[b]
H&\geq\frac{K_u}{2}\int\rho|u|^4dx+\frac{K_\omega}{2}\int\rho|\omega|^4dx+(c_\nu K_\theta-C_AK_u-C_BK_\omega-C)\int\rho\theta^2dx
\\
&\quad +\mu\int|\nabla u|^2dx+c_d\int|\nabla\omega|^2dx+\mu_r\int|\bar\omega|^2dx.
\end{aligned}
\end{equation}

We choose $K_\omega$, $K_u$, and $K_\theta$ successively by setting
\begin{equation}\label{K_u_K_omega_K_theta}
\begin{cases}
K_\omega=1+\max\bigg\{\frac{4C}{c_0+2c_d},\frac{8C}{B}\bigg\},
\\
K_u=1+\max\bigg\{\frac{16(C+C_BK_\omega)}{\mu},\frac{8(C+CK_\omega)}{A}, \frac{8C}{A\mu_r}\bigg\},
\\
K_\theta=1+\max\bigg\{\frac{2(C+C_AK_u+C_BK_\omega)}{\kappa},\frac{1+C_AK_u+C_BK_\omega+C}{c_\nu}\bigg\}.
\end{cases}
\end{equation}
Next, we choose $\varepsilon$ sufficiently small so that
\begin{align}\label{varepsilon}
\varepsilon(K_u+K_\omega+K_\theta)\leq\frac{1}{4}.
\end{align}
Thus, it follows from \eqref{K_u+K_omega+K_theta}, \eqref{varepsilon}, and \eqref{K_u_K_omega_K_theta} that
\begin{equation}\label{3.51}
\begin{aligned}[b]
	&\frac{d}{dt}H+\frac{\mu K_u}{4}\int|u|^2|\nabla u|^2dx+\frac{A\mu_rK_u}{4}\int|\bar\omega|^2|u|^2dx+\frac{AK_u}{4}\int|u|^2Q_\omega dx
	\\
	&\quad+\frac{(c_0+2c_d)K_\omega}{2}\int|\omega|^2|\nabla\omega|^2dx+\frac{B\mu_rK_\omega}{2}\int|\bar\omega|^2|\omega|^2dx+\frac{BK_\omega}{4}\int|\omega|^2Q_udx
	\\
	&\quad+\frac{\kappa K_\theta}{2}\int|\nabla\theta|^2dx+\frac{1}{4}\int\rho|u_t|^2dx+\frac{1}{4}\int\rho|\omega_t|^2dx
	\\
	&\leq C\|\theta\|_{L^r}^{\frac{2r}{2r-3}}\bigg(\int\rho|u|^4dx+\int\rho|\omega|^4dx+\int\rho\theta^2dx+\|\nabla u\|_{L^2}^2+\|\nabla\omega\|_{L^2}^2+\|\bar\omega\|_{L^2}^2\bigg).
\end{aligned}
\end{equation}
Finally, by \eqref{bound_condition}, \eqref{H_low_bound}, \eqref{3.51}, and Gronwall's inequality, we obtain \eqref{theta^2+u^4+omega^4+nablau+nablaomega}. This completes the proof of Lemma \ref{lem_theta^2+u^4+omega^4+nablau+nablaomega}.
\end{proof}
\begin{proof}[\noindent\textbf{\textit{Proof of Theorem~\ref{thm1.1}}}]
Suppose that \eqref{blowup_criterion} fails, i.e., \eqref{bound_condition} holds.
By Lemma \ref{lem_theta^2+u^4+omega^4+nablau+nablaomega}, the constant $C$ in the estimate is independent of $T$ for $0<T<T^*<+\infty$. It follows from \eqref{theta^2+u^4+omega^4+nablau+nablaomega} and  \eqref{Gagliardo1} that
\begin{align*}
\int_0^T\left(\|u\|_{L^6}^4+\|\omega\|_{L^6}^4\right)dt\leq CT\sup_{0\leq t\leq T}\left(\|\nabla u\|_{L^2}^2+\|\nabla\omega\|_{L^2}^2\right)^2\leq CT^*.
\end{align*}
Combining this with \eqref{bound_condition}, we obtain
\begin{align}\label{3.61}
\|\rho\|_{L^\infty(0,T;L^\infty)}+\|u\|_{L^{4}(0,T; L^{6})}+\|\omega\|_{L^{4}(0,T; L^{6})}\leq M_1.
\end{align}
Here $M_1$ is independent of $T$. Taking $s_1=s_2=4$ and $r_1=r_2=6$, we see that \eqref{serrin_index} is satisfied. Letting $T\to T^*$ in \eqref{3.61}, we arrive at a contradiction to \eqref{zhong_blowup}. This proves \eqref{blowup_criterion}.
\end{proof}

\vspace{6mm}
\noindent {\bf Acknowledgements:}
The first and second authors were supported by the Basic and Applied Basic Research Foundation of Guangdong Province (No. 2026A1515012081) and the National Natural Science Foundation of China (No. 12571233). The third author was supported by the National Natural Science Foundation of China (No. 12571233) and the Basic and Applied Basic Research Foundation of Guangdong Province (No. 2026A1515012081).

\vspace{6mm}

\noindent {\bf Data Availability:} No datasets were generated or analysed for this study.

\noindent {\bf Conflicts of Interest:} The authors declare that they have no conflicts of interest.

\end{document}